\documentclass[letterpaper,runningheads,envcountsame,envcountsect,orivec]{llncs}
\usepackage[headings]{fullpage}
\usepackage[T1]{fontenc}
\usepackage{lmodern}
\usepackage{amsmath,amssymb,mathtools,booktabs,tikz-cd}
\usepackage{microtype}
\usepackage[unicode,hidelinks,hypertexnames=false,bookmarksnumbered=true,bookmarksdepth=2]{hyperref}
\hypersetup{pdftitle={Lean-Formalized Proof of the Internal Language Conjecture for Homotopy Type Theory and Elementary ∞-Toposes},
 pdfauthor={Yoshihiro Maruyama, Kiyoshi Seya},
 pdfsubject={A formal proof of the equivalence induced by context localization},
 pdfkeywords={Homotopy type theory, Elementary ∞-topos, Internal language conjecture, Simplicial localization}}
\newcommand{\C}{\mathcal C}
\newcommand{\T}{\mathcal T}
\newcommand{\X}{\mathcal X}
\newcommand{\E}{\mathcal E}
\newcommand{\B}{\mathcal B}
\newcommand{\D}{\mathcal D}
\newcommand{\F}{\mathcal F}

\newcommand{\Map}{\operatorname{Map}}
\newcommand{\Fun}{\operatorname{Fun}}
\newcommand{\Ctx}{\operatorname{Ctx}}
\newcommand{\Ty}{\mathsf{Ty}}
\newcommand{\Id}{\mathsf{Id}}
\newcommand{\El}{\mathsf{El}}
\newcommand{\Eq}{\mathsf{Equiv}}
\newcommand{\refl}{\mathsf{refl}}
\newcommand{\id}{\mathrm{id}}
\newcommand{\lcc}{\mathrm{lcc}}
\newcommand{\op}{\mathrm{op}}
\newcommand{\ho}{\mathrm{h}}
\newcommand{\core}{^{\simeq}}

\newcommand{\code}[1]{\texttt{\detokenize{#1}}}
\newcommand{\arxivref}[1]{\href{https://arxiv.org/abs/#1}{arXiv:#1}}
\newenvironment{lean}{\begin{center}\small\ttfamily\begin{tabular}{@{}l@{}}}{\end{tabular}\end{center}}
\newcommand{\ind}{\hspace*{1.2em}}
\title{Lean-Formalized Proof of the Internal Language Conjecture for Homotopy Type Theory and Elementary \texorpdfstring{$\infty$}{∞}-Toposes}
\titlerunning{Lean-Formalized Proof of the Internal Language Conjecture}
\author{Yoshihiro Maruyama\inst{1} \and Kiyoshi Seya\inst{2}}
\authorrunning{Y. Maruyama and K. Seya}
\institute{Kyoto University\\
\email{maruyama@i.h.kyoto-u.ac.jp}
\and Nagoya University\\
\email{seya.kiyoshi.s8@s.mail.nagoya-u.ac.jp}}

\begin{document}
\maketitle

\begin{abstract}
We present a Lean-formalized proof of the internal language conjecture for
elementary $\infty$-toposes and homotopy type theory with enough
univalent universes. The proof uses
context localization to identify the $\infty$-category of strict models
localized at weak equivalences with that of elementary $\infty$-toposes.
Translations correspond to functors preserving finite limits and
dependent products, and homotopies between translations correspond
to natural equivalences.
The formalization develops a boundary criterion for equivalences of
spaces and a finite approximation criterion for equivalences of
localizations.
\end{abstract}

\section{Introduction}

We present a Lean~4 formalization~\cite{Artifact} of the internal
language theorem for homotopy type theory and elementary
$\infty$-toposes~\cite{Paper}. The formalization develops several
techniques for reasoning about $\infty$-categorical localizations.
We prove full faithfulness by testing one simplex boundary at a time,
establish equivalences of localizations by simultaneous approximation
of finite families of arrows, and construct coherent comparisons while
prescribing their restriction to a subdiagram. These constructions
allow us to carry out the proof directly in the theory of quasicategories.

A type $A$ over a context $\Gamma$ describes a family
$\Gamma.A\to\Gamma$. A term of $A$ is a section of this family,
and substitution acts by pullback. Consider two successive substitutions
$\Theta\xrightarrow{\tau}\Delta\xrightarrow{\sigma}\Gamma$.
In a strict model, $A[\sigma][\tau]\equiv A[\sigma\circ\tau]$.
In an $\infty$-category, the universal property of pullback gives a
canonical equivalence between the two families over $\Theta$.
Can we recover a model with strict substitution from these categorical semantics?
How much of a translation between two models can we recover from
its action on contexts?

For a strict model $M$ of homotopy type theory with enough univalent
universes, let $LM$ be the
$\infty$-category obtained by inverting internal equivalences in its
category of contexts. Then $LM$ is an elementary $\infty$-topos
(Definition~\ref{def:topos}). Under the size hypothesis of
Section~\ref{sec:localizations}, every such topos is equivalent to some $LM$,
and the reconstruction is functorial on any full subcategory spanned
by a small set of toposes.

For fixed models $M,N$, a translation is a morphism $M\to N$ in the
localization $\X$ of strict models at weak equivalences. Under the same
hypothesis, context localization induces an equivalence of spaces
\begin{equation}\label{eq:main}
 q:\Map_{\X}(M,N)\ \xrightarrow{\ \simeq\ }\
       \Fun_{\lcc}(LM,LN)\core .
\end{equation}
On the right are functors preserving finite limits and dependent products,
with natural equivalences as paths. Each such functor is naturally
equivalent to $q(f)$ for some translation $f$. We can also lift a
prescribed natural equivalence $a:q(f)\simeq q(g)$ between the images
of two given translations. A lift of $a$
consists of a path $h:f\simeq g$ and a homotopy from $q(h)$ to $a$.
The space of such pairs is contractible.

Two finiteness arguments lie at the heart of the proof. The first
concerns the reconstruction of strict models, and the second concerns
the recovery of higher homotopies between translations.

\paragraph{One universe for several types.}
To code $\prod_{x:A}B(x)$, we need codes for $A$ over $\Gamma$ and
for $B$ over $\Gamma.A$ in the same universe. If the first code $a$
decodes to an equivalent type $A'$, the product operation expects its
second input over $\Gamma.A'$. To use $B$ directly, we need
$\El(a)\equiv A$. Starting from a common univalent classifier for a
finite list of families, Section~\ref{sec:graph} constructs one decoder
that recovers each prescribed type exactly.

\paragraph{One reconstruction for a boundary.}
Realizing a functor $LM\to LN$ on the right-hand side of~\eqref{eq:main}
gives a strict map
$P\to Q$ with $LP\simeq LM$ and $LQ\simeq LN$. To compare $P,Q$ with
$M,N$ in $\X$, we realize a diagram with prescribed models
(Theorem~\ref{thm:relative}). This comparison is a key step in proving
full faithfulness.

For a triangle, we seek a single comparison at each vertex shared by
both incident edges. In Lean, we represent a whole
boundary in the space of translations by a single cylinder
$\partial\Delta^n\times\Delta^1\to\X$ with constant ends $M,N$.
Up to homotopy, it involves only finitely many models
(Lemma~\ref{lem:finite}). Just as one universe serves a given list of
types, one reconstruction serves all the faces of a given boundary.
The boundary criterion of Lemma~\ref{lem:boundary} allows the
reconstruction to depend on the boundary. We can therefore establish
full faithfulness one boundary at a time.

\paragraph{Relative realization.}
The relative realization theorem (Theorem~\ref{thm:relative}) connects
these two arguments. It allows us to reconstruct a strict
diagram of models from a coherent diagram of elementary
$\infty$-toposes, respecting a prescribed realization on a full sieve
up to objectwise weak equivalence. The first finiteness argument
ensures that each reconstructed model has enough univalent universes.
For the second, we apply relative realization twice. We first
reconstruct the full subcategory spanned by the localizations of the
finitely many models involved in a boundary. We then compare the
reconstructed diagram with the original one by prescribing both at the
outer vertices of a cospan. The resulting comparison is natural with
respect to all arrows in the diagram and therefore applies simultaneously
to every face of the boundary.

\paragraph{Related work.}
Kapulkin and Lumsdaine formulated internal language conjectures for the
homotopy theory of type theories~\cite{KL}. The finite-limit case was
studied using tribes~\cite{KS} and proved using $\infty$-type theories~\cite{NU}.
Kapulkin established local cartesian closure for localized models~\cite{Kapulkin},
and Cherradi proved a Dwyer--Kan equivalence for $\pi$-tribes~\cite{Cherradi}.
Apol and Petrowitsch obtained univalent classifiers from type-theoretic
models~\cite{AP}.
The internal language conjecture for homotopy type theory and elementary
$\infty$-toposes was proved in~\cite{Paper}, and the proof was subsequently
formalized in Lean~4~\cite{Artifact}.
We refer to~\cite{Paper} for further discussion of related work.

\paragraph{Organization of the paper.}
Section~\ref{sec:theorem} defines the two $\infty$-categories and states
the internal language theorem. Section~\ref{sec:test} constructs the
context localization functor and reduces full faithfulness to finite
tests. Section~\ref{sec:relative} proves the relative realization
theorem, which Section~\ref{sec:proof} uses to reconstruct strict models
and complete the proof. Section~\ref{sec:lean} explains how to check
the proof in Lean and derive the lifting result for natural equivalences.

\section{The internal language correspondence}\label{sec:theorem}

\subsection{Types, codes and strict homomorphisms}

In a split contextual model, the empty context $1$ is terminal. Each context
has a unique presentation as a finite telescope of extensions beginning
at $1$. A type $A\in\Ty_M(\Gamma)$ specifies a display
$\Gamma.A\to\Gamma$, and terms of $A$ are sections. Substitution along
$\sigma:\Delta\to\Gamma$ forms a chosen pullback display for $A[\sigma]$.
Substitution on types and terms satisfies the identity and composition
laws strictly.

We use a unit type with dependent elimination, dependent sums with pairing
and dependent elimination, intensional identity types, and dependent
products with judgmental $\beta$ and $\eta$. The unit, sum and identity
eliminators compute judgmentally at their constructors. Sum induction
gives propositional $\eta$. The chosen identity eliminator is based
path induction. For fixed $x:A$, a motive $C(y,p)$ with
$y:A$ and $p:\Id_A(x,y)$, and $d:C(x,\refl_x)$, it gives
\[
  J_x(C,d,y,p):C(y,p),\qquad J_x(C,d,x,\refl_x)\equiv d .
\]
Function extensionality supplies a map from pointwise paths to a path
between functions, with a propositional computation rule at reflexivity.
All these operations are stable under substitution.

A \emph{strict universe} has a closed type $U$, a decoding family
$a:U\vdash\El(a)$, code operations for the four type formers, and a
witness that the map
\[
  \Id_U(a,b)\longrightarrow\Eq(\El(a),\El(b))
\]
defined by path induction is an equivalence. Here $\Eq(A,B)$ consists
of functions with contractible fibers. Decoding commutes
judgmentally with the four code operations.
Each code operation is specified in its generic parameter context,
and its instances are obtained by substitution.

\begin{definition}\label{def:enough}
An \emph{exact code} for $A$ is a term $a$ with $\El(a)\equiv A$.
A model has \emph{enough univalent universes} if for every finite list
of judgments $\Gamma_i\vdash A_i$ there is a single strict universe
$U$ with an exact code $\Gamma_i\vdash a_i:U$ for each $A_i$.
\end{definition}

Consider the two judgments $\Gamma\vdash A$ and $\Gamma.A\vdash B$
from the introduction. Definition~\ref{def:enough} gives codes $a$ and
$c(x)$ in one universe. Since $\El(a)\equiv A$, the context in which
$c$ is given is exactly the context required by the product operation.
Its decoding law gives
\begin{equation}\label{eq:pi}
 \El(\widehat\Pi(a,c))\equiv\prod_{x:\El(a)}\El(c(x))
                         \equiv\prod_{x:A}B(x).
\end{equation}

\noindent\begin{minipage}{\linewidth}
In Lean, the model's judgmental equality is expressed by equality in
its set of types. The declarations in \code{Models.ClosedDecoder} and
\code{Models.StrictUniverse} make the quantifiers explicit.
\begin{lean}
abbrev ExactCode (A : M.Ty $\Gamma$) := \{a : D.Code $\Gamma$ // D.el a = A\}\\[3pt]
def HasEnoughUniverses : Prop :=\\
\ind $\forall$ L : List (TypeInContext M), $\exists$ V : StrictUniverse M empty U S J P,\\
\ind\ind $\forall$ t $\in$ L, Nonempty (V.toClosedDecoder.ExactCode t.2)
\end{lean}
Here \code{D} is a decoder and \code{U S J P} denote the four structures
for the type formers. Each entry \code{t} carries its own context
\code{t.1} and type \code{t.2}. The quantifier over lists precedes the
choice of \code{V}, which is then fixed for all entries of that list.
\end{minipage}\par\smallskip

Let $\C$ be the ordinary category of models with enough univalent universes.
A homomorphism preserves the split contextual structure and the chosen
type and term operations strictly, including $J$, the sum eliminator and
the function-extensionality data. Since the field \code{enough}
of \code{StrictModel} is a proposition, homomorphisms need not preserve
any particular choice of universes.

\subsection{Families and their classifiers}

Let $\E$ be a finitely complete, locally cartesian closed
$\infty$-category. Write $\E\core$ for its maximal subgroupoid.
An arrow $p:\widetilde U\to U$ is \emph{univalent} if for every $\Gamma$
the decoding map
\begin{equation}\label{eq:classify}
 d_{p,\Gamma}:\Map_\E(\Gamma,U)\longrightarrow(\E_{/\Gamma})\core,
 \qquad a\longmapsto a^*p
\end{equation}
is a monomorphism of spaces. Equivalently, decoding identifies the code
space with a union of components of the slice core. In particular, paths
between codes correspond to equivalences over the base~\cite{GK}.
Write $S_p$ for the class of pullbacks of $p$, closed under equivalence.

\begin{definition}\label{def:topos}
A \emph{closed univalent classifier} is a univalent $p$ for which $S_p$
contains $\id_1$ and the relative diagonal
$\Delta_p:\widetilde U\to\widetilde U\times_U\widetilde U$,
and contains $fg$ and $\Pi_f g$ for every composable pair
$Z\xrightarrow{g}Y\xrightarrow{f}X$ in $S_p$. Here $\Pi_f$ is right adjoint
to pullback along $f$. We call $\E$ an \emph{elementary $\infty$-topos}
if each arrow belongs to $S_p$ for some such $p$~\cite{Paper}.
\end{definition}

The relative diagonal has a direct interpretation. For a code $a:\Gamma\to U$
and terms $x,y$ of the type it classifies, the pair $(x,y)$ defines a map
$\Gamma\to\widetilde U\times_U\widetilde U$. Pulling back $\Delta_p$ along
it gives the identity family of $x$ and $y$. Thus $\Delta_p\in S_p$
keeps the identity type in the same universe. Univalence, in turn,
describes paths between the \emph{codes} themselves.

\begin{lemma}\label{lem:joint}
Every finite list of arrows in an elementary $\infty$-topos has a common
closed univalent classifier.
\end{lemma}
\begin{proof}
List all domains and codomains as $X_i$. For each $X_i\to1$, choose a
classifier $p_i:E_i\to U_i$ as in Definition~\ref{def:topos} and a
point $e_i:1\to U_i$ classifying $\id_1$. Choose such a classifier $q$
for the arrow $\prod_i p_i$. Pull this product back to $U_j$ by using
the identity in coordinate $j$ and $e_i$ elsewhere. The resulting arrow
is equivalent to $p_j$. Thus $S_q$ contains each $p_j$ and, by
pullback, each $X_j\to1$. Now factor
each $f:A\to B$ in the list as
\[
 A\xrightarrow{(\id_A,f)} A\times B\xrightarrow{\mathrm{pr}_2}B .
\]
The first map is a pullback of $\Delta_{B\to1}$ along
$(f\mathrm{pr}_1,\mathrm{pr}_2)$. This diagonal is itself a pullback of
$\Delta_q$. The second map is a pullback of $A\to1$. Composition gives
$f\in S_q$. For the empty list, take a classifier of $\id_1$.\qed
\end{proof}

The field \code{ElementaryTopos.classifiers} in Lean expresses this finite
form of the axiom. Its equivalence with Definition~\ref{def:topos}
is \code{ElementaryTopos.joint_iff_per_arrow}.

\subsection{Two localizations and one functor}\label{sec:localizations}

A homotopy between substitutions is a sequence of paths between
corresponding entries, with each later entry transported along the
preceding paths. Let $H_M$ consist of substitutions admitting inverses
up to such homotopies. Let $W$ consist of strict homomorphisms inducing
equivalences on the ordinary categories of contexts modulo homotopy.
We form two $\infty$-categorical localizations
\[
 LM=\Ctx(M)[H_M^{-1}],\qquad \X=\C[W^{-1}].
\]
Let $\T$ have elementary $\infty$-toposes as objects and functors preserving
finite limits and dependent products as arrows. Preservation of $\Pi$
means that the canonical map $F(\Pi_f g)\to\Pi_{Ff}(Fg)$ is an equivalence.
The mapping spaces of $\T$ are the cores of the full subcategories of
the corresponding functor categories spanned by these functors. Context localization defines $L:\X\to\T$.

Fix a universe level $u$ for contexts, substitutions, types and small
simplicial presentations. The two $\infty$-categories $\X$ and $\T$ live
at level $u+1$. The standing size hypothesis \code{UnboundedRanks} says that for
every cardinal of level $u$ there is a strictly larger strongly inaccessible
cardinal of level $u$.

\begin{theorem}[Internal language theorem, \cite{Paper,Artifact}]\label{thm:main}
The following statements hold for $L$.
\begin{enumerate}
\item $L:\X\to\T$ is an equivalence of $\infty$-categories.
\item For each $M,N$ in $\C$, the map $q$ induced by $L$ in~\eqref{eq:main}
is an equivalence of spaces.
\item For any full subcategory $D:K\hookrightarrow\T$ with a small set of
vertices, there exist $R:K\to\X$ and a natural equivalence $\epsilon:LR\simeq D$.
\item Fix any full inclusion $D:K\hookrightarrow\T$, a functor
$R:K\to\X$ and a natural equivalence $\epsilon:LR\simeq D$.
Given $j:J\to\X$ with $Lj$ taking values in $K$, write
$m:J\to K$ for its corestriction. The space of pairs
\begin{equation}\label{eq:unit}
  \eta:j\simeq Rm,\qquad H:(\epsilon m)\circ L\eta\simeq\id_{Lj}
\end{equation}
is contractible. Here $J$ may be any simplicial set at level $u+1$.
\end{enumerate}
\end{theorem}

In part~1, the Lean predicate \code{IsCategoricalEquivalence} asserts
the existence of a functor $G:\T\to\X$ with natural equivalences
$\id_\X\simeq GL$ and $LG\simeq\id_\T$.
Part~3 constructs $R$ on a small collection of vertices together with
\emph{all} maps among them. Part~4 applies to every full subcategory
for which $R$ and $\epsilon$ are given, with no smallness assumption
on its set of vertices. Each point of the space in~\eqref{eq:unit}
includes the homotopy $H$ as part of its data.

\paragraph{Proof strategy.}
Section~\ref{sec:test} constructs $L$ and reduces full faithfulness
to a question about a single simplex boundary. Up to homotopy, that
boundary involves only finitely many models. To compare all its faces
at once, we need to reconstruct a diagram with prescribed models.
Section~\ref{sec:relative} establishes the relative realization theorem
that makes this possible. Section~\ref{sec:proof} uses it twice.
The first application constructs $R$ and $\epsilon$ and gives essential
surjectivity. The second compares the reconstructed models with the
original ones and supplies the map required by the boundary criterion.
Once $L$ is an equivalence, the contractibility in part~4 follows by
passing to functor categories.

\section{From context localization to a finite test}\label{sec:test}

We use quasicategories to model $\infty$-categories and Kan complexes
to model spaces. We will use the same extension property twice, first
to define $L$ on the localization of models and then to keep the
endpoints of a family of translations fixed.

\subsection{Localization with prescribed restrictions}\label{sec:completion}

For a simplicial set $A$ with a family $V=(v_i)_{i\in I}$ of marked edges, let
$\mathbb I$ be the nerve of the groupoid on two objects with a unique
arrow between each ordered pair. Form the pushout on the left and
then apply functorial inner horn completion to $A^+$.
\[
\begin{tikzcd}[column sep=large,row sep=1.4em]
 \coprod_{i\in I}\Delta^1 \arrow[r,"{(v_i)}"] \arrow[d,hook] & A \arrow[d] \\
 \coprod_{i\in I}\mathbb I \arrow[r] & A^+ \arrow[r] & A[V^{-1}]
\end{tikzcd}
\]
Each copy of $\mathbb I$ supplies a coherent inverse for the corresponding
edge. For the completion we use the countable small object argument
of~\cite[Prop.~4.1.3.2 and Cor.~4.1.3.3]{Kerodon}. Starting with
$K_0=A^+$, form $K_{m+1}$ by attaching a copy of $\Delta^n$ along
every map $\Lambda_i^n\to K_m$ with $0<i<n$. We take
\[
  A[V^{-1}]=\operatorname*{colim}_{m<\omega}K_m.
\]
Attaching a simplex for every inner horn makes the construction
functorial. The map $A^+\to A[V^{-1}]$ is inner anodyne and bijective
on vertices. By finite presentability, each inner horn in the colimit
factors through some $K_m$ and has a filler in $K_{m+1}$. Thus
$A[V^{-1}]$ is a quasicategory. In Lean, \code{InnerFibrantReplacement}
applies the small object argument to the map from $A^+$ to the terminal
simplicial set.

For a quasicategory $Q$, write $\Fun_V(A,Q)$ for the full subcategory
on the diagrams inverting the marked edges. The formal result
\code{MarkedEdgeLocalization.completion_rlp} says that
\begin{equation}\label{eq:restrict}
 \Fun(A[V^{-1}],Q)\longrightarrow\Fun_V(A,Q)
\end{equation}
has the right lifting property against all monomorphisms of simplicial
sets. For each $v_i$, the construction extends the diagrams specifying
inverses from the boundary of the parameter space and then extends
across the inner horn completion.
In particular, the case $\varnothing\hookrightarrow\Delta^0$ gives an
extension of an individual diagram. The case
$\partial\Delta^1\hookrightarrow\Delta^1$ allows us to extend a
transformation with prescribed extensions of its source and target. We will use the
latter case with a constant transformation in the proof of Lemma~\ref{lem:finite}.

\subsection{How a map becomes a type}

\begin{definition}[Roofs over a context]\label{def:roofs}
Fix $B\in\Ctx(M)$. A \emph{context fibration} over $B$ is a map
isomorphic over $B$ to a finite composite of displays. Let $\F_B$ be
the full subcategory of the ordinary slice $\Ctx(M)_{/B}$ on these maps.
Write $W_B$ for the class of arrows of $\F_B$ whose underlying
substitutions lie in $H_M$. We call these arrows \emph{marked}.

For $P,R\in\F_B$, the objects of $\operatorname{Roof}_B(P,R)$ are
diagrams $P\xleftarrow{w}Z\xrightarrow{g}R$ in $\F_B$ with $w$ an
\emph{acyclic fibration}, that is, a marked arrow whose underlying
substitution is a context fibration. A morphism of roofs from $(w,g)$
to $(w',g')$ is a map $h:Z\to Z'$ over $B$ satisfying $w'h=w$ and
$g'h=g$.
\end{definition}

Write $\mathrm{B}\operatorname{Roof}_B(P,R)$ for the classifying space
of the roof category, obtained by inverting all its morphisms.
We use these spaces to prove the slice equivalence
of \code{Semantics.Proposition23Objects},
\begin{equation}\label{eq:slice}
  \F_B[W_B^{-1}]\ \simeq\ (LM)_{/B}.
\end{equation}
We first compute the mapping spaces on the left.

\begin{lemma}[Roof calculus]\label{lem:roofs}
Fix $P\in\F_B$.
\begin{enumerate}
\item For every $f:R\to T$ in $W_B$, postcomposition induces an equivalence
\[
  f_*:\mathrm{B}\operatorname{Roof}_B(P,R)
  \xrightarrow{\simeq}\mathrm{B}\operatorname{Roof}_B(P,T).
\]
\item For every $R\in\F_B$, evaluation of roofs induces an equivalence
\[
  \mathrm{B}\operatorname{Roof}_B(P,R)
  \xrightarrow{\simeq}\Map_{\F_B[W_B^{-1}]}(P,R).
\]
\end{enumerate}
\end{lemma}
\begin{proof}
If $f$ is an acyclic fibration, pulling back the right leg of a roof
along $f$ gives a right adjoint to postcomposition, since acyclic
fibrations are stable under pullback. The adjunction induces an
equivalence on classifying spaces.

For a general $f\in W_B$, use the mapping path factorization of its
graph $(\id_R,f)$ over $B$,
\[
  R\xrightarrow{i}Z\xrightarrow{(u,v)}R\times_B T,
  \qquad ui=\id_R,\quad vi=f,
\]
where $i\in W_B$ and $(u,v)$ is a context fibration. Both projections
from $R\times_B T$ are context fibrations, so $u$ and $v$ are as well.
Both belong to $W_B$ by two-out-of-three. Thus $u_*$ and $v_*$
are equivalences. Since $u_*i_*\simeq\id$, the map $i_*$ is also
an equivalence, and the first assertion follows from $f_*\simeq v_*i_*$.

Put $\D_B=\F_B[W_B^{-1}]$. By the first assertion, the family
$R\mapsto\mathrm{B}\operatorname{Roof}_B(P,R)$ descends to $\D_B$.
Let $E_P\to\D_B$ be the corresponding left fibration. To prove the
second assertion, we show that the identity roof gives an initial
object of $E_P$.

Let $\mathcal R_P$ be the category of roofs with source $P$ and varying
target. Its morphisms are commuting maps of diagrams fixing $P$.
Each roof $(w,g)$ fits into a natural zigzag in $\mathcal R_P$
\[
  (\id_P,\id_P)\ \longleftarrow\ (w,\id_Z)\ \longrightarrow\ (w,g).
\]
Projection to the target sends the left arrow to $w\in W_B$.
In Lean, a left fibrant replacement over $N\F_B$ followed by extension
over the localization (\code{extends_completion}) gives a left anodyne
map $j:N\mathcal R_P\to E_P$. Its restriction to the roofs with target
$R$ exhibits the fiber over $R$ as their classifying space.

Let $e$ be the image of the identity roof. Since $j$ sends arrows
over $W_B$ to equivalences, we can coherently invert the image of the
left arrow to obtain a cone from $e$ to $j$.
At the identity roof both arrows are identities, so we can
choose the cone to be constant there. The projection $(E_P)_{e/}\to E_P$
is a left fibration. Lifting against $j$ extends the cone to one on
$\id_{E_P}$ whose component at $e$ is the identity. Hence $e$ is initial.

The left legs of the roofs form a pointwise equivalence in $\D_B$
from the diagram of apices to the constant diagram at $P$. Inverting
this equivalence and composing with the right legs gives the coherent
evaluation $(w,g)\mapsto g w^{-1}$. This defines a map over $\D_B$
from $N\mathcal R_P$ to $(\D_B)_{P/}$. Since the latter projects to
$\D_B$ by a left fibration, the map extends along $j$ to a map of
left fibrations $E_P\to(\D_B)_{P/}$. It carries $e$ to an object
equivalent to $\id_P$ and hence is an equivalence
by~\cite[Cor.~5.6.6.20]{Kerodon}. Taking fibers over $R$ gives the
evaluation map up to homotopy and proves the second assertion.\qed
\end{proof}

In Lean, the two assertions are \code{postcompose_weak_equivalence}
and \code{sourceEvaluation_equivalence} in \code{FibrantSliceCocycles}.

Apply Lemma~\ref{lem:roofs} both over $B$ and at the empty context.
For $P=(P_0\xrightarrow{p_0}B)$ and $R=(R_0\xrightarrow{r_0}B)$,
the comparison identifies the roof space over $B$ with the homotopy
fiber at $p_0$ of
\[
 \Map_{LM}(P_0,R_0)\xrightarrow{\,r_0\circ(-)\,}\Map_{LM}(P_0,B).
\]
A point of this fiber supplies a map together with a homotopy making
the triangle over $B$ commute. This is the mapping space in the slice,
giving full faithfulness in~\eqref{eq:slice}.

For essential surjectivity, one can see explicitly how a map becomes
a type. Represent the source and target telescopes by iterated
dependent sums and the unit type. For a map $f:A\to B$ of closed types, use
\[
    b:B\ \vdash\ \sum_{a:A}\Id_B(fa,b).
\]
The total context is equivalent to $A$ by path induction, with
$a\mapsto(fa,(a,\refl_{fa}))$ as a homotopy inverse to the projection
$(b,(a,p))\mapsto a$.
For a roof $1.A\xleftarrow{w}Z\xrightarrow{g}1.B$ with $w$ an acyclic
fibration, choose a homotopy inverse $s$ of $w$. Identify $w$ over
$1.A$ with a composite of displays. Starting at $s$, lift the homotopy
$ws\simeq\id_{1.A}$ by successive transport along these displays.
The other endpoint $s'$ satisfies $ws'=\id_{1.A}$ strictly
(\code{splitEpi_of_acyclic_fibration}).
Since $w$ becomes invertible after localization, $s'$ represents its
inverse, so $f=gs'$ represents the roof. Reindexing along the
comparison map produces a display over the original base.

The empty context gives a terminal object. Under~\eqref{eq:slice},
substitution squares become pullbacks, and the display presentations
above give pullbacks along arbitrary maps. Currying
on displays, together with function extensionality, gives the adjunction
between substitution and dependent product after localization.
Transport along display presentations gives the adjunction for each
map. The functor $F$ induced by a strict homomorphism preserves the
terminal object, the substitution squares and the evaluation maps.
Transposing the image of evaluation gives the canonical comparison
$F(\Pi_f g)\to\Pi_{Ff}(Fg)$. It is invertible for displays, hence
for arbitrary maps by transport, independently of the choice of slice
adjunctions.

For a strict universe $V$, apply localization to its decoding display
to obtain $p_V$. The internal type of equivalences between two decoded
types represents the object of equivalences between the corresponding
families. The comparison map from the diagonal sends reflexivity to
the identity equivalence. Path induction identifies it with the interpretation
of the map in the univalence rule. The univalence witness in $V$ therefore
identifies paths between codes with equivalences between the corresponding
decoded families. The four code operations give the
unit, composition, relative diagonal and dependent product conditions
of Definition~\ref{def:topos} for this same $p_V$.
For a finite list of arrows, apply Definition~\ref{def:enough} to
their display presentations. The resulting single $p_V$ classifies
the entire list, as expressed by \code{common_decoder}.

\subsection{How the homotopy category detects equivalences}

The isomorphism \code{homotopyCategoryIso} identifies $\ho(LM)$ with
the category of contexts modulo internal homotopy, naturally in strict
maps. Why does the definition of $W$ then suffice to control higher
paths? Consider a functor $F:\D\to\E$ between finitely complete
$\infty$-categories that preserves finite limits and induces a fully
faithful functor on homotopy categories.
For $x,y$ over $B$, a morphism from $x$ to $y$ in $\ho(\D_{/B})$ amounts
to a section of $x\times_B y\to x$ in that category. The projection
$\D_{/B}\to\D$ is a right fibration. For any arrow in the slice, its
sections in $\ho(\D_{/B})$ correspond bijectively to the sections of
its image in $\ho(\D)$. Indeed, lifting the triangle expressing the section
equation supplies a section. If two sections have the same image in
the homotopy category, lifting a triangle comparing them produces an
endomorphism of their common source that relates the two sections. Composing with their common retraction
identifies this endomorphism with the identity.

Full faithfulness of $\ho(F)$ gives a bijection on sections of the
projected arrow in the homotopy categories. Since $F$ preserves the
pullback defining the slice product, the same holds for sections in
the slices. Thus full faithfulness on homotopy categories passes to
slices, where the induced functor again preserves finite limits.

To iterate, let $f:X\to Y$, put $\D'=\D_{/X}$, and regard the
graph of $f$, $s=(\id_X,f)$, as a section of $a:X\times Y\to X$. We obtain
\begin{equation}\label{eq:loop}
  \Omega_f\Map_\D(X,Y)\simeq\Map_{\D'_{/a}}(s,s).
\end{equation}
Indeed, $\Map_{\D'}(\id_X,a)\simeq\Map_\D(X,Y)$. An endomorphism of
$s$ over $a$ consists of an endomorphism $u$ of $\id_X$ in $\D'$ together
with a homotopy $su\simeq s$. Since the space of such $u$ is contractible,
the remaining datum is a loop at $s$.
Thus the loop space is equivalent to an endomorphism space in an
iterated slice, naturally with respect to $F$.
The proof of \code{SliceInvariant.loops} retains the basepoint in this
comparison. Iterating~\eqref{eq:loop} gives bijections on components of all iterated
loop spaces at every basepoint, hence equivalences on mapping spaces.
For a member of $W$, the induced functor on homotopy categories is
also essentially surjective. Its action on localized contexts is
therefore an equivalence.

The proof in~\cite{Paper} applies Cisinski's criterion for exact functors
of fibration categories. In Lean, we show directly that a
finite-limit-preserving functor between finitely complete
$\infty$-categories is fully faithful whenever it induces a fully
faithful functor on homotopy categories. Iterating~\eqref{eq:loop}
reduces the comparison of higher homotopy groups of mapping spaces to
the comparison of endomorphism sets in the homotopy categories of
iterated slices.

We can now use~\eqref{eq:restrict} to descend context localization
along the localization of models. Lean constructs $\T$ as the homotopy coherent
nerve of a simplicial category whose mapping spaces are the Kan complexes
$\Fun_{\lcc}(\E,\E')\core$.

\noindent\begin{minipage}{\linewidth}
The theorem \code{Proposition23.restriction} records the following
equality, with $f\gg g$ denoting $g\circ f$.
\begin{lean}
modelLocalizationUnit $\gg$ L = nerveMap strictFunctor $\gg$ toTarget
\end{lean}
Here \code{modelLocalizationUnit} is the localization map $N\C\to\X$,
and \code{strictFunctor} sends each model to its localized category of
contexts and each strict homomorphism to the induced functor.
The map \code{toTarget} sends the nerve of the underlying ordinary
category of elementary $\infty$-toposes and locally cartesian closed
functors into the homotopy coherent nerve $\T$.
The equality holds on the entire nerve $N\C$. Thus every composable string of
strict homomorphisms has the prescribed image under $L$.
\end{minipage}

\subsection{One boundary at a time}

For fixed $M,N$, put
\begin{equation}\label{eq:p}
 X=\Map_{\X}(M,N),\qquad Y=\Map_{\T}(LM,LN),\qquad p=\Map(L):X\to Y.
\end{equation}
We want to recover translations and all their homotopies. How much
of an inverse to $p$ do we need to construct at once?

\begin{lemma}[Boundary criterion]\label{lem:boundary}
A map $p:X\to Y$ of Kan complexes is an equivalence if and only if,
for every $n\geq0$ and $t:\partial\Delta^n\to X$, there exists
$s:Y\to X$ with $ps$ an equivalence and $spt\simeq t$.
\end{lemma}
\begin{proof}
A homotopy inverse works for every $t$. Conversely, fix $y\in Y$
and write $F_y(p)=\{(x,\gamma)\mid\gamma:y\to p(x)\}$ for the homotopy
fiber. The projection $F_y(p)\to X$ is a Kan fibration, being the
pullback of endpoint evaluation on the space of paths starting at $y$.
Given $a:\partial\Delta^n\to F_y(p)$, let $t$ be its projection
to $X$. Choose $s$ for $t$ and lift $spt\simeq t$ through this fibration
with final endpoint $a$. The initial endpoint
$a'=(spt,\gamma')$ factors as
\[
 \partial\Delta^n\xrightarrow{(pt,\gamma')}F_y(ps)
       \xrightarrow{(v,\gamma)\,\mapsto\,(sv,\gamma)}F_y(p).
\]
Since $ps$ is an equivalence, $F_y(ps)$ is a contractible Kan complex.
Fill $(pt,\gamma')$ there and compose with the second map to fill $a'$.
Extend the lifted homotopy over this filler using the trivial cofibration
\[
 (\Delta^n\times\{0\})\cup(\partial\Delta^n\times\Delta^1)
       \hookrightarrow\Delta^n\times\Delta^1 .
\]
The final endpoint fills $a$, including the case $n=0$.
Hence all homotopy fibers are contractible.\qed
\end{proof}

In \code{InternalLanguage.Boundary}, the existential quantifier for
$s$ comes \emph{after} the choice of $t$. The predicate
\code{IsSpaceEquivalence} asserts the existence of a simplicial
homotopy inverse.
\begin{lean}
def BoundaryTest : Prop :=\\
\ind $\forall$ (n : $\mathbb N$) (t : ($\partial\Delta$[n] : SSet.\{u\}) $\longrightarrow$ X), $\exists$ s : Y $\longrightarrow$ X,\\
\ind\ind IsSpaceEquivalence (s $\gg$ p) $\land$ Nonempty (SSet.Homotopy (t $\gg$ p $\gg$ s) t)
\end{lean}
When $n=1$, the map $a:\partial\Delta^1\to F_y(p)$ in the proof
specifies two points of the homotopy fiber.
Using the same $s$ for both lets us join the two corresponding points
in $F_y(ps)$ by a path, since this fiber is contractible.
In higher dimensions, we likewise need one choice for all faces.

\subsection{Why finitely many models suffice}

A simplicial set is finite if it has finitely many nondegenerate simplices.
In particular, each $\partial\Delta^n$ is finite, including the empty
boundary for $n=0$.

\begin{lemma}[Finite support]\label{lem:finite}
Given finitely many maps $t_i:A_i\to X$ from finite simplicial sets,
there is a full subcategory $\C_0\subseteq\C$ on finitely many objects,
including $M,N$, such that all the $t_i$ factor up to homotopy through
$\Map_{\C_0[W_0^{-1}]}(M,N)$ with $W_0$ the induced marking.
\end{lemma}
\begin{proof}
For each finite set $S$ of models, let $\X_S$ be the localization of
the full subcategory on $S$. Functoriality of localization gives a filtered
diagram of simplicial sets. Form its colimit
$U=\operatorname{colim}_S\X_S$. It is a quasicategory since each inner
horn factors through a single stage. There is a canonical map $r:U\to\X$.

Every simplex of $N\C$ is a finite string of arrows. Thus the units at
the stages assemble to a map $N\C\to U$ inverting $W$. By~\eqref{eq:restrict},
it extends to $j:\X\to U$. The maps $rj$ and $\id_\X$ agree on $N\C$.
Lifting the constant transformation there gives
\[
   \X\xrightarrow{j}U\xrightarrow{r}\X,\qquad
   rj\simeq\id_\X\quad\text{stationary on every vertex}.
\]
Here every vertex comes from $N\C$ by construction.

A map $A_i\to X$ is presented by a cylinder $A_i\times\Delta^1\to\X$
with constant ends $M,N$. After composition with $j$, the finite
cylinder factors through some stage. Each of its two endpoint equations holds
after passage to a larger stage, by finite presentability of $A_i$.
Take a common stage for these data and the two endpoints, including
$M,N$ even when the family of tests is empty. Projecting
back along $r$ gives the required factorizations. Stationarity ensures
that the homotopies take place in the mapping space with both endpoints
fixed.\qed
\end{proof}

\pagebreak[2]
\begin{remark}[Strict finite support]\label{rem:strict-support}
For the completion of Section~\ref{sec:completion}, the finite tests
in Lemma~\ref{lem:finite} factor strictly through a common stage.
We form $\X_S$ and $\X$ at the same universe level $u+1$, use the
maps induced by the inclusions of full subcategories and model mapping
spaces by cylinders with fixed endpoints.

Let $\C_S$ be the full subcategory on $S$ and $W_S$ its induced
marking. Each simplex of $N\C$ uses finitely many objects, and every
marked arrow occurs as soon as its endpoints do. Thus $(N\C,W)$ is
the filtered colimit of the pairs $(N\C_S,W_S)$, with the colimit
taken both on nerves and on indexing sets of marked arrows.
By the pushout formula, attaching the copies of $\mathbb I$ commutes
with these colimits. So does each step of inner horn completion,
since the horns are finitely presentable. Taking the colimit over
the steps shows that the canonical map
$r:\operatorname*{colim}_S\X_S\to\X$ is an isomorphism of simplicial sets.

The finite sets $S$ containing $M,N$ form a cofinal subposet.
In degree $n$, fixing the two ends of a cylinder imposes a pullback
condition on maps out of $\Delta^n\times\Delta^1$. Both this product
and $\Delta^n$ are finitely presentable, and filtered colimits of sets
commute with finite limits. Hence the canonical map
\[
  \operatorname*{colim}_{S\supseteq\{M,N\}}\Map_{\X_S}(M,N)
  \xrightarrow{\cong}\Map_{\X}(M,N)
\]
is an isomorphism of simplicial sets. Each $A_i$ is finitely
presentable, so each $t_i$ factors through some stage. Since the
family is finite, we can choose a single finite $S$ containing $M,N$
and maps $t_{i,S}:A_i\to\Map_{\X_S}(M,N)$ such that
$t_i=(\iota_S)_*t_{i,S}$ for all $i$, where $\iota_S:\X_S\to\X$
is induced by inclusion.

The Lean proof of Lemma~\ref{lem:finite} uses the extension
property~\eqref{eq:restrict} in place of this colimit calculation.
The resulting factorization up to homotopy also holds after passing
to a small presentation of the chosen stage.
\end{remark}

The hom-sets of $\C_0$ may be infinite. In
\code{FiniteSupport.factor_small}, Lean reindexes the objects by a
small type, so that we can apply the realization theorem of
Section~\ref{sec:relative}. In~\cite{Paper}, finite hammocks~\cite{DK}
establish finite support, and a subsequent argument on homotopy groups
establishes full faithfulness. The formalization works directly with
cylinders in the quasicategorical localization. The homotopy
$rj\simeq\id_\X$, stationary on vertices, suffices to transfer every
finite test while preserving both endpoints. We can therefore use the resulting
factorization directly in the boundary criterion.

Write $i_*:\Map_{\C_0[W_0^{-1}]}(M,N)\to X$ for the map induced by
inclusion. By Lemma~\ref{lem:finite}, any given boundary $t$ factors
as $t\simeq i_*t_0$ for some $\C_0$. To apply Lemma~\ref{lem:boundary},
it therefore suffices to find $s:Y\to X$ with $ps$ an equivalence
and $sp i_*\simeq i_*$.

How can finitely many models suffice to define $s$ on all of $Y$?
Let $K$ be the full subcategory of $\T$ spanned by the objects $LP$
for $P\in\C_0$. Since $M,N\in\C_0$, fullness gives
$\Map_K(LM,LN)\simeq Y$, including all higher homotopies.
Reconstruction on $K$ thus gives a map from all of $Y$ to the space
of translations between the reconstructed models. A natural equivalence
between the original diagram and its reconstruction identifies the
reconstructed endpoints with $M,N$.
Naturality supplies one homotopy $sp i_*\simeq i_*$ for all faces of $t$.

\section{Realizing diagrams by strict models}\label{sec:relative}

To define $s$, we reconstruct models from the localizations of the
objects of $\C_0$ in Lemma~\ref{lem:finite} and compare the resulting
models with the original ones. Both steps use the following theorem.
For a strict diagram $F:I\to\C$, write $[F]:NI\to\X$ for its image
under localization and $LF$ for $L[F]$. For a small ordinary category $I$, a
\emph{full sieve} $I_r\subseteq I$ is a full subcategory closed under
taking sources of arrows with target in $I_r$. Thus arrows crossing
between the two parts always point out of the prescribed part $I_r$.

\begin{theorem}[Relative realization, \cite{Paper,Artifact}]\label{thm:relative}
Let $E:NI\to\T$ be a coherent diagram.
Suppose given a strict diagram $M:I_r\to\C$ on a full sieve and a
natural equivalence $e:LM\simeq E|_{NI_r}$. There exist a strict diagram
$P:I\to\C$, a strict natural transformation $\nu:P|_{I_r}\to M$ and
a natural equivalence $\epsilon:LP\simeq E$ fitting into the following
comparison triangle.
\[
\begin{tikzcd}[column sep=3em,row sep=1.6em]
 LP|_{NI_r} \arrow[rr,"L\nu"] \arrow[dr,swap,"\epsilon|_{NI_r}"] &&
 LM \arrow[dl,"e"]\\
 & E|_{NI_r} &
\end{tikzcd}
\]
Each $\nu_i$ lifts types and terms strictly and belongs to $W$.
If $E(\alpha)$ is an equivalence, then $P(\alpha)\in W$.
\end{theorem}

Strict lifting means surjectivity on types over each source context
and on terms of each fixed source type. The Lean theorem
\code{Realization.theorem_3_1} supplies a \code{Witness}.
Its \code{triangle} field is a $2$-simplex of
the functor quasicategory with precisely the displayed edges,
witnessing $e\circ L\nu\simeq\epsilon|_{NI_r}$.

We apply this theorem in two cases. With the empty sieve, it reconstructs
a strict diagram of models from a coherent diagram of elementary
$\infty$-toposes. In the second case, consider the cospan
$0\to1\leftarrow2$, prescribe models $M^0,M^2$ at its outer vertices,
and choose $E$ so that both arrows are sent to equivalences with a
common target.
The result is a zigzag
\begin{equation}\label{eq:zig}
 M^0\xleftarrow{\nu_0}P_0\longrightarrow P_1
               \longleftarrow P_2\xrightarrow{\nu_2}M^2
\end{equation}
in $W$. Taking the product of this shape with a small ordinary category
$J$ gives a zigzag of natural transformations of strict $J$-diagrams,
each an objectwise weak equivalence.

\paragraph{Overview of the proof of Theorem~\ref{thm:relative}.}
The key idea is to make the choices at different vertices compatible
with every transition map. For example, forming a dependent sum and then applying a
transition map of $P$ must give exactly the same type as first applying
the transition to the inputs and then forming their sum. We therefore
construct the type formers once for the whole diagram.

We begin with a single family of types and terms. On the sieve, it
records the types and terms of the prescribed models. Elsewhere it
records arrows and their sections. Along an arrow $\alpha:i\to k$
leaving the sieve, we interpret a type and a term of $M_i$ as a
display and a section, then carry them into $E_k$ using context
localization, $e_i$ and $E(\alpha)$. This gives a common description
of context extension at every vertex.

We then present this family in simplicial presheaves. We represent
each type by a triple consisting of its original interpretation, a
chosen display and an equivalence relating the two. The display
determines how to extend a context, while the equivalence lets us
compare the extension with its original interpretation. Substitution
becomes precomposition.
We enforce the computation rules on generic inputs so that the same
equations hold after every substitution.

We obtain enough universes by turning homotopies into exact codes. In the product
example~\eqref{eq:pi}, decoding the first input must recover
exactly the type $A$ on which the second input depends. Classification supplies
a path between the first coordinates of two triples. To obtain
an exact code, we lift the decoder to the space of triples and factor
its graph. We can then lift the given path twice, first to a path
ending at the prescribed triple and then, using the graph factorization,
to a path of universe codes over a fixed base. The final code decodes
to the prescribed triple exactly. One factorization serves every entry
of a finite list once we choose a common rank bound.

Finally, finite telescopes of these triples give the contexts of
$P_i$. Evaluating the telescopes gives the strict comparison
$\nu_i:P_i\to M_i$ on the sieve and recovers $E_i$ after localization
at the remaining vertices. The same distinction governs univalence.
On the sieve, we lift the given witness along $\nu_i$. Elsewhere
univalence of the classifier makes the space of presentations of a
classified family contractible. We realize this contraction by a
cylinder of telescopes and use based path induction to obtain the
internal witness.

\subsection{A common family of types and terms}

We now construct the common family of types and terms.
Begin with a diagram $G$
whose value at $i\in I_r$ is $N\Ctx(M_i)$ and whose value at each
remaining $k$ is $E_k$. For an arrow $\alpha:i\to k$ leaving the
sieve, use
\[
 N\Ctx(M_i)\xrightarrow{\lambda_i}LM_i
       \xrightarrow{e_i}E_i\xrightarrow{E(\alpha)}E_k ,
\]
where $\lambda_i$ is context localization. To supply all the coherences,
Lean constructs a cylinder from $G$ to $E$. It prescribes $e\lambda$
on the sieve, the identity cylinder on its complement and $E$ on the
top. Every simplex meeting both parts ends outside the sieve, so its
last vertical edge is an identity. This is the edge used to fill the
remaining prisms in \code{Foundations.MixedCylinder}.

Let $\B\to N(I^\op)$ be the cartesian unstraightening of $G$.
Its objects, called \emph{tests}, are pairs $(k,z)$ with $k\in I$ and
$z\in G_k$. A map $(k,z)\to(i,x)$ over $\alpha^\op$ amounts to a map
$z\to G_\alpha x$ in $G_k$. Thus the
representable $y(i,x)$ has the following values, with a projection
to the discrete presheaf $H_i$ that remembers the summand.
\begin{equation}\label{eq:yoneda}
 y(i,x)(k,z)\simeq
 \coprod_{\alpha:i\to k}\Map_{G_k}(z,G_\alpha x)
   \longrightarrow H_i(k,z)=\operatorname{Hom}_I(i,k).
\end{equation}
The functor $r_i:x\mapsto(y(i,x)\to H_i)$ is fully faithful by Yoneda.
Indeed, a map $r_i x\to r_i x'$ over $H_i$ corresponds to a point of
$y(i,x')(i,x)$ in the identity summand, namely a map $x\to x'$ in $G_i$.
For $\alpha:i\to k$, precomposition gives $h_\alpha:H_k\to H_i$,
with $h_\alpha^*r_i\simeq r_kG_\alpha$.

Over these tests, form a map of presheaves $S\to T$ sending each
type--term pair to its underlying type. We call vertices in $I_r$
\emph{prescribed} and those outside $I_r$ \emph{semantic}. An arrow
between vertices of different kinds is called \emph{mixed}.
At a prescribed vertex $i$, let
$T(i,x)$ be the discrete space of types over $x$ in $M_i$, and let
$S(i,x)$ be the discrete space of pairs $(A,t)$ with $t:A$. At a semantic vertex, take
$T(k,z)=((E_k)_{/z})\core$ and let $S(k,z)$ be the space of arrows
to $z$ equipped with a section. Along a mixed arrow, carry a display
and its section into $E_k$ and pull them back along $z\to G_\alpha x$.
By Yoneda, a code $A:y(i,x)\to T$ determines a type over $x$ at a
prescribed vertex and an arrow to $x$ at a semantic vertex. Write $x.A$
for the context extension in the first case and the domain of the
arrow in the second. In both cases,
\[
 y(i,x)\times_T S\simeq y(i,x.A).
\]
On each summand of~\eqref{eq:yoneda}, a map to the extended context
is exactly a map to the base together with a section of the induced
family. Iterating this observation describes the parameters of type
formers. For example, at a semantic vertex, a sum is represented by
the composite display. The space of its presentations equipped with
an equivalence from that composite is contractible. This allows the
chosen pairing on the sieve to extend coherently. The formal proof
uses right fibrations to represent these presheaves and extends the
operations together with their computation data.

\subsection{From families to strict operations}\label{sec:strict}

To define substitution by composition of maps, the formalization
passes to simplicial presheaves. It uses the simplicial category of
right representables $\B_{/b}\to\B$ with mapping complexes over $\B$.
Evaluation at the identity of $b$ compares maps out of a representable
with the fiber at $b$. The simplicial enrichment gives strictly
associative composition, so that successive substitutions agree
strictly with substitution along the composite.

For a simplicial category $\mathcal A$, a presheaf enriched in simplicial
sets can be written as an ordinary presheaf on tests $(b,[n])$. An arrow
$(b,[n])\to(c,[m])$ consists of $\alpha:[n]\to[m]$ and
$f\in\mathcal A(b,c)_n$. Composition is
\[
    (\beta,g)\circ(\alpha,f)=(\beta\alpha,(\alpha^*g)\circ f).
\]
This is \code{Test.comp} in \code{Strictification.TowerTests}.
This description allows us to bound the number of simplices and construct
small families using ordinary presheaves while retaining simplicial
path lifting.

Present the family of types and terms by a fibration $d:S_0\to T_0$
between fibrant objects in the injective model structure. Cofibrations
are monomorphisms and weak equivalences are objectwise weak equivalences
of simplicial sets.

We use generic choices for substitution~\cite{LW} and strict univalent
universes in presheaf models~\cite{Shulman}. The formalization constructs
a tower of univalent fibrations $\pi_n:\widetilde U_n\to U_n$ and a top
stage $\pi_\Omega$. Cartesian inclusions connect each stage to the
next and to $\pi_\Omega$.
The universe bases are fibrant. At rank $n$, $\pi_n$ classifies
injective fibrations whose fibers at every test $(b,[m])$ have
cardinality less than $\kappa_n$.
We use \code{UnboundedRanks} to choose strongly inaccessible cardinals
$\kappa_0<\kappa_1<\cdots<\Omega$. We take $\kappa_0$ above the size
of the initial data, including $d$, and $\kappa_{n+1}$ above the size of
stage $n$ and its auxiliary objects.

We form the object $Q_n$ of type codes and its display
$\widetilde Q_n\to Q_n$ by setting
\begin{equation}\label{eq:triple}
 Q_n=\sum_{b:T_0}\sum_{c:U_n}\Eq\big((S_0)_b,(\widetilde U_n)_c\big),
 \qquad \widetilde Q_n=Q_n\times_{U_n}\widetilde U_n .
\end{equation}
The first coordinate remembers a type in the common family, the second
chooses a strict display, and the third compares the two. More precisely,
\code{Triples.homEquiv} identifies a map $X\to Q_n$ with maps
$b:X\to T_0$, $c:X\to U_n$ and a weak equivalence
$b^*S_0\to c^*\widetilde U_n$ over $X$. The projection $b_n:Q_n\to T_0$
is a trivial fibration. Indeed, $d$ is already classified at
rank zero, and univalence makes the space of codes equipped with
such equivalences contractible. The fibration property follows
from the construction of the object of equivalences.

Using the same formula at the top stage, call a map $X\to Q_\Omega$
\emph{of rank at most $n$} if it factors through the inclusion
$\iota_n:Q_n\hookrightarrow Q_\Omega$. The inclusions
$Q_n\hookrightarrow Q_{n+1}$ commute with the maps to $Q_\Omega$.
Types are maps of finite rank. Substitution is precomposition and
preserves each rank bound. In particular, the two substitutions of the
introduction give $(A\circ\sigma)\circ\tau=A\circ(\sigma\circ\tau)$.
Each type former acts on the top stage
and preserves every common bound on its input ranks. The tower
construction achieves this by extending classifying squares relative to
already classified subobjects. Thus its generic choices agree along
the inclusions.

To see how the computation rule for dependent sums is made strict,
let $Z\to V$ be the composite of two input displays over a generic
parameter object $V$. A coherent sum display $D\to V$ comes with
a pairing map $i:Z\to D$, a map $r:D\to Z$ given by the two projections,
and a homotopy $H:ri\simeq\id_Z$ over $V$. Write $P_VZ$ for the object of paths in
the fibers of $Z\to V$. The construction in \code{SplitSumPair} replaces
$D$ by
\[
 D'=D\times_{r,Z,\mathrm{ev}_0}P_VZ,\qquad
 j(z)=(i(z),H_z),\qquad \rho(d',\gamma)=\gamma(1).
\]
Then $\rho j=\id_Z$ strictly, so $j$ is a monomorphism. The projection
$q:D'\to D$ is a trivial fibration and $qj=i$.

Let $B_i$ and $B_j$ parametrize motives equipped with a branch
for $i$ and $j$, respectively. Pullback along $q$ sends
$(C_0,t_0)$ to $(q^*C_0,t_0)$, since $j^*q^*C_0=i^*C_0$.
The induced map $B_i\to B_j$ is a weak equivalence. Indeed,
precomposition with $q$ induces a weak equivalence on motives
by fibrancy of the object of motive codes, and the branch
fibration for $i$ is the pullback of that for $j$.

Over a weakly equivalent presentation $T\to B_i$ carrying the
coherent eliminator $s_0$, its computation homotopy gives
\[
  j^*q^*s_0=i^*s_0\simeq t_0.
\]
Since $j$ is a cofibration and the motive is fibrant,
restriction of sections is a Kan fibration. Lifting this path
from $q^*s_0$ gives a section satisfying the computation rule
strictly over $T$. To descend this solution, factor the weak
equivalence $T\to B_j$ as a trivial cofibration followed by
a trivial fibration. The fibration of strict solutions over
$B_j$ allows extension across the first map. Pullback along
a section of the second then gives the generic eliminator
$\mathsf{split}_{C,t}$ satisfying $j^*\mathsf{split}_{C,t}=t$.
Making this choice at the generic motive and branch gives the strict
computation law after every substitution. A similar argument applies
to unit elimination and based path induction. For products, an actual bijection
of term sets implements currying and application, so the two inverse
laws give $\beta$ and $\eta$. The construction transports function
extensionality together with its computation witness, since the type
of the latter depends on the chosen operator.

\subsection{How a homotopy gives an exact code}\label{sec:graph}

Return to the inputs $\Gamma\vdash A$ and $\Gamma.A\vdash B$
of~\eqref{eq:pi}. A common classifier determines the first coordinate
of each triple in~\eqref{eq:triple} up to a path. For the second
input to have exactly the required context, decoding the first code
must recover the entire triple for $A$. We obtain equality of all
three coordinates by factoring the graph of a lift of the decoder.

Let $n$ be a common rank bound as in Section~\ref{sec:strict}.
Fix $i$ and put $H=H_i$. Choose a candidate universe base $a:H\to T_0$
and a decoder $\beta:B_0=a^*S_0\to T_0$. Write $r:B_0\to H$ for the projection.
Since $b_n$ is a trivial fibration, $\beta$ lifts to a map
$k:B_0\to Q_n$. Factor $(r,k)$ as a trivial cofibration followed by
a fibration,
\begin{equation}\label{eq:graph}
 B_0\xrightarrow[\sim]{\ell} B'
    \xrightarrow{(r',g)} H\times Q_n,\qquad
 (r',g)\ell=(r,k).
\end{equation}
The cardinal bound at stage $n+1$ is chosen to accommodate these
factorizations for all candidates at stage $n$.
The factorization~\eqref{eq:graph} lets us lift paths of triples while keeping the
map to $H$ fixed. Since $Q_n$ is fibrant, $B'\to H\times Q_n\to H$ is a fibration.
The bound on $B'$ lets us classify it at rank $n+1$. Using $\ell$ as the
comparison in~\eqref{eq:triple} gives a split display $D\to H$ with
an isomorphism $\phi:D\cong B'$ over $H$. Define the new decoder by
$\delta=\iota_n g\phi$. The universe has rank at most $n+1$,
while its decoded types have rank at most $n$.

\begin{lemma}[Exact decoding]\label{lem:exact}
Let $u:X\to H$ and $c:X\to Q_n$. If $t:X\to B_0$ lies over $u$ and
$\beta t\simeq b_nc$, there is a map $v:X\to D$ over $u$ with
$\delta v=\iota_n c$.
\end{lemma}
\begin{proof}
In the first square below, prescribe the endpoints $kt$ and $c$ of
a lift of the given path. In the second, use that lifted path $w$
with the $H$-coordinate held fixed.
\[
\begin{tikzcd}[column sep=3.6em,row sep=2em]
 X\times\partial\Delta^1 \arrow[r,"{(kt,c)}"] \arrow[d,hook] &
 Q_n \arrow[d,"b_n"] \\
 X\times\Delta^1 \arrow[r,swap,"\beta t\,\simeq\, b_nc"] \arrow[ur,dashed,"w" description] & T_0
\end{tikzcd}
\qquad\qquad
\begin{tikzcd}[column sep=4.4em,row sep=2em]
 X\times\{0\} \arrow[r,"\ell t"] \arrow[d,hook] &
 B' \arrow[d,"{(r',g)}"]\\
 X\times\Delta^1 \arrow[r,swap,"{(u\,\mathrm{pr}_X,w)}"] \arrow[ur,dashed,"\widetilde w" description] &
 H\times Q_n
\end{tikzcd}
\]
The first lift exists because $b_n$ is a trivial fibration. The second
exists because the endpoint inclusion is a trivial cofibration. At
time $1$, $z=\widetilde w(-,1)$ satisfies $r'z=u$ and $gz=c$. Thus
$v=\phi^{-1}z$ has $\delta v=\iota_n g z=\iota_n c$.\qed
\end{proof}

The proof of \code{Candidate.graph_lift} implements both squares.
In \code{Realization.CoverageLift}, \code{L} records the tower
and its graph factorizations, and \code{C} records the candidate
universe $(a,\beta)$ together with the factorization
in~\eqref{eq:graph} and its size bound. The input and output
conditions take the following form, with $r$ denoting the map
$u$ of the lemma and $c$ now a top-stage code.
\begin{lean}
def Represents (r : X $\longrightarrow$ H) (c : X $\longrightarrow$ L.filtration.top.right) : Prop :=\\
\ind $\exists$ t : X $\longrightarrow$ fiber d C.a, t $\gg$ fst d C.a = r $\land$ Connected (t $\gg$ C.$\beta$) (c $\gg$ base d p$_0$)\\[3pt]
def Decodes (r : X $\longrightarrow$ H) (c : X $\longrightarrow$ L.filtration.top.right) : Prop :=\\
\ind $\exists$ t : X $\longrightarrow$ C.D, t $\gg$ fst q$_0$ C.code = r $\land$ t $\gg$ C.decoder = c
\end{lean}
The local names $\mathtt{p}_0$ and $\mathtt{q}_0$ denote the top-stage
ambient and triple displays, respectively. The predicate \code{Connected}
gives a path of first coordinates.
The lemma \code{Candidate.exact_code} takes a rank bound and a proof
of \code{Represents} and produces a proof of \code{Decodes}.

\subsection{Building the model from telescopes}

We first construct each $P_i$ as a \code{PreModel}, with all the
specified type-theoretic structure but without assuming
Definition~\ref{def:enough}. Its category of contexts and the
class $H_{P_i}$ of internal homotopy equivalences are already
defined at this stage.

The contexts of $P_i$ are finite telescopes of these codes starting
at $H_i$. Write $X_\Gamma$ for the evaluation of a telescope $\Gamma$.
For a finite-rank code $c:X_\Gamma\to Q_\Omega$, the extension
$\Gamma.c$ evaluates to the chosen pullback
\[
 X_{\Gamma.c}=X_\Gamma\times_{Q_\Omega}\widetilde Q_\Omega
    \longrightarrow X_\Gamma .
\]
Terms of $c$ are sections of this projection.
In \code{Realization.TelescopeBasic}, Lean defines telescopes and their
evaluations together by induction on length. Here \code{F} is the tower
of triple displays and \code{snoc} extends a telescope by one code.
\begin{lean}
def Ctx : Type u := $\Sigma$ n : $\mathbb N$, (levels F H n).ctx\\[2pt]
theorem X\_snoc ($\Gamma$ : Ctx F H) (a : Code F (X $\Gamma$)) :\\
\ind X (snoc $\Gamma$ a) = fiber F.top.hom a.val := rfl
\end{lean}
The simultaneous construction keeps contexts small by avoiding a
quantifier over all presheaves. The proof \code{rfl} shows that the
displayed equality for the evaluation of an extension holds definitionally. A substitution
$\Delta\to\Gamma$ is a map $X_\Delta\to X_\Gamma$ over $H_i$.

To reindex a telescope along $\alpha:i\to k$, begin with
$h_\alpha:H_k\to H_i$. At each extension, precompose the code with
the comparison of evaluations already constructed. The pullback
determines the next comparison uniquely from its two projections.
Induction then gives strict preservation of identities and composition
both on telescopes and on substitutions.

At a prescribed vertex, evaluation of the first coordinate defines the
normalization map $\nu_i:P_i\to M_i$. The third coordinate compares the
displays together with their generic terms. For each dependent
eliminator, we also compare the motive, the branch and the resulting
section simultaneously. This places the normalized result and the
result of the chosen eliminator in $M_i$ on the normalized inputs
in the same connected component of the prescribed term space.
Since this space is discrete, the two terms are equal. Thus $\nu_i$
preserves the chosen dependent eliminators strictly. A lift of
a type uses a rank-zero presentation. Given a type $A$ in $P_i$ and a
term $t:\nu_i A$, the comparison of displays provides a lift
$\widetilde t:A$. Since the prescribed term space is discrete,
$\nu_i\widetilde t=t$ holds strictly.

At a semantic vertex $i$, write $\operatorname{ev}_i(\Gamma)=X_\Gamma$.
The \emph{identity telescope} of $\Gamma$ represents pairs of substitutions
into $\Gamma$ together with a homotopy between them as in
Section~\ref{sec:localizations}. For each entry of $\Gamma$ we adjoin
two variables $x,y$. We transport $x$ along the preceding paths and
adjoin a path from the result to $y$.
Each element of $H_i(k,z)$ is an arrow $i\to k$, so every test
over $H_i$ is semantic by the sieve condition. At each such test the
identity family presents the relative diagonal, so the space of based
paths with variable endpoint is contractible at each stage of the
telescope. Thus the first endpoint projection is a trivial fibration
with section given by reflexivity. The joint endpoint map is a fibration,
so the identity telescope evaluates to a path object over $H_i$.
Internal homotopy therefore agrees with simplicial homotopy over $H_i$
(\code{semantic_witness_iff}). Every map over $H_i$ between evaluations
is a substitution. Since evaluations are cofibrant and fibrant in the
slice, weak equivalences between them are precisely homotopy equivalences.
Applying the homotopy criterion to both inverse laws gives, for every
substitution $f$ (\code{semantic_weak_iff}),
\[
 f\in H_{P_i}\quad\Longleftrightarrow\quad
 \operatorname{ev}_i(f)\text{ is an objectwise weak equivalence}.
\]

Call $Y$ over $H_i$ a \emph{representative} of $x\in E_i$ if it admits
a weak equivalence from $r_i x$ over $H_i$. It is \emph{bounded} if its total number of simplices
across all tests is below some $\kappa_n$. By induction, each $X_\Gamma$
represents some $x$ and is bounded, since $H_i$ has size below $\kappa_0$
and the ranks in $\Gamma$ have a common bound.
The family $A_x$ corresponding to the single display $x\to 1$
represents $x$.
For any fibrant representative $Y$ of $x$, the span
$A_x\xleftarrow{\sim}r_i x\xrightarrow{\sim}Y$ yields a weak equivalence
$u:A_x\to Y$ over $H_i$ by cofibrancy of $A_x$ and fibrancy of $Y$.
If $Y$ has size below $\kappa_n$, then $\pi_n$ classifies it and $u$
supplies the third coordinate of~\eqref{eq:triple}. Thus $Y$ is
isomorphic to the evaluation of a telescope of length one. Evaluation therefore identifies
$\Ctx(P_i)[H_{P_i}^{-1}]$ with the localization of the bounded
fibrant representatives.

The proof in~\cite{Paper} compares bounded and arbitrary fibrant
representatives using Cisinski's criterion. Here we establish the
comparison by simultaneous approximation of finite families of arrows.

Consider now all representatives that are bounded or fibrant. For any
finite collection of arrows, keep bounded objects fixed. In each
unbounded $Y$, start with the image of $u$ and choose a homotopy inverse
$v$ of $u$. Close the subsets simultaneously under restrictions, the
given arrows and the homotopies $uv\simeq\id_Y$. Countably many steps
suffice and preserve a common bound $\kappa_n$ by regularity and the
bound on the tests. For the resulting $S\subseteq Y$, $uv$ factors
through $S$ and the homotopy restricts to $S$. Hence $S\hookrightarrow Y$
is a homotopy equivalence and $r_i x\to A_x\to S$ exhibits $S$ as a
representative, possibly nonfibrant.

For a finite set $d$ of arrows, write
$r_Y^d:S_dY\hookrightarrow Y$ for the chosen inclusions. Monicity makes
the restriction of each arrow in $d$ unique. Whenever $f,g,gf\in d$,
uniqueness therefore ensures that restriction preserves their composition.

For a simplicial set $Z$, a \emph{germ of $n$-simplices} is an
equivalence class of families $(z_d)_d$ with $z_d\in Z_n$, indexed by
finite sets $d$ of arrows. Two families are identified if they agree
for every $d\supseteq d_0$ for some finite set $d_0$ of arrows.
Faces and degeneracies act componentwise.

Every simplex of the nerve involves only finitely many arrows, including
their composites. Thus each simplicial identity for the restrictions
holds for all sufficiently large $d$, ordered by inclusion. Passing to
germs of these families turns eventual equalities into equalities of
simplices. The inclusions $r_Y^d$ similarly give a cylinder stationary
on the bounded subcategory.

To prove full faithfulness, factor the induced map of localizations as
an inner anodyne map followed by an inner fibration $p$. For each
lifting problem against $\partial\Delta^n\hookrightarrow\Delta^n$
with $n\geq1$, the cylinder gives a filler in germs, represented by a
family of simplices $(v_d)_d$. Each prescribed face equation holds for
all sufficiently large $d$, as does the equation $pv_d=b$ for the given
base simplex $b$. Since there are only finitely many equations,
a single $d$ satisfies them simultaneously. Thus $v_d$ fills the
original square (\code{Approx.descend}). These lifts give full
faithfulness, while the weak equivalences $r_Y^\varnothing$ give
essential surjectivity.

By \code{Approx.equivalence}, inclusion of bounded representatives
into this intermediate category induces an equivalence on localizations.
Functorial fibrant replacement preserves each bound. On each side, the
natural weak equivalence from the identity to fibrant replacement
shows that fibrant replacement is inverse to the inclusion of fibrant
objects after localization. Thus inclusion induces an equivalence between
the localization of the bounded fibrant representatives and that of all
fibrant representatives.
Relative Yoneda identifies the resulting mapping spaces with those of $E_i$.

To construct a single universe for a given finite list of types in $P_i$,
choose a common bound $n$ for their ranks, taking $n=0$ for the empty
list. At a semantic vertex, use Lemma~\ref{lem:joint} for the corresponding
displays. At a prescribed vertex, use Definition~\ref{def:enough} for the
normalized types.
These choices give a single pair $(a,\beta)$ and an instance
of \code{Represents} for each entry. Lemma~\ref{lem:exact} supplies exact
codes with the same decoder $\delta$ for all of them. In the example
of~\eqref{eq:pi}, the code for $A$ thus decodes to $A$ itself, so
the code for $B$ can be used over $\Gamma.A$ without transport.

Apply the lemma again to the generic parameters for each code operation.
For example, the two decoded inputs to a product have rank at most $n$
because they come from $\delta$. Their product has the same bound.
Closure under $\Pi$ ensures that the same universe classifies their
product. The lemma supplies
the product code with the equality in~\eqref{eq:pi} after every
substitution.

It remains to show that the resulting universe is univalent.
At a prescribed vertex, the normalization map lifts the original
univalence witness as a term. At a semantic vertex, let $D$ be the new
code object. Consider the projection and its section
\[
 s:(a,b:D,\,e:\Eq(\El(a),\El(b)))\longrightarrow D,\qquad
 s(a,b,e)=a,\qquad d(a)=(a,a,\id).
\]
For fixed $a$, each pair $(b,e)$ presents $\El(a)$ as a pullback of the
classifier. By univalence of the original classifier in $E_i$, the space
of such presentations equipped with a comparison equivalence from
$\El(a)$ is contractible.

To realize a path between two such pullback squares in context $\Gamma$,
we use a \emph{cylinder of telescopes}. It consists of a telescope $C$,
a substitution $\pi:C\to\Gamma$ and a trivial cofibration
$j:X_\Gamma\times\Delta^1\to X_C$ with
$\operatorname{ev}_i(\pi)\circ j=\mathrm{pr}_1$. We extend the path of
codes across $j$ and the path of maps between total spaces across the
pullback of $j$ along the reindexed display. The two ends of $j$ induce
sections of $\pi$ along which we recover the given squares exactly.
Applying this construction to
the generic triple and its image under $ds$ gives
$ds\simeq\id$. Thus $s$ is an internal equivalence. Based path induction
gives the same conclusion for the source projection on triples
$(a,b,p:\Id_D(a,b))$. The map from paths to equivalences commutes with
these projections, hence is itself an equivalence. Acyclic displays at
a semantic vertex have sections, so the criterion
\code{univalence_iff_source} turns this calculation into a term of the
univalence type.

This proves the universe property in \code{lemma_3_6}. Since
\code{enough} is a proposition, the choices for individual lists
impose no further conditions on the transition maps. Thus the $P_i$
form a strict diagram $P:I\to\C$.
At a prescribed vertex, we lift entire telescopes by lifting their types
one at a time. By lifting terms, we show that $\nu_i$ is full on
substitutions and reflects homotopies between them. Hence $\nu_i$ induces
an equivalence on homotopy categories of contexts and belongs to $W$.

\paragraph{Assembling the comparison.}
To make the vertexwise comparisons coherent along chains of transitions,
we record the arrow along which each context is transported to $i$.
Let $\mathcal A_i$ have objects $(\beta:j\to i,\Gamma)$ with
$\Gamma\in\Ctx(P_j)$. An arrow from $(\beta,\Gamma)$ to $(\gamma:k\to i,\Delta)$
consists of $\alpha:j\to k$ with $\gamma\alpha=\beta$ and a substitution
$\sigma:\Delta\to P(\alpha)\Gamma$ in $P_k$. Transport to $i$ reverses
the arrow, giving $P(\gamma)\sigma:P(\gamma)\Delta\to P(\beta)\Gamma$.

The objects of the subdivision $D_i=\Delta/N\mathcal A_i$ are chains
$x:[m]\to\mathcal A_i$. A morphism from $x$ to $y:[n]\to\mathcal A_i$
is an order-preserving map $u:[m]\to[n]$ with $x=y\circ u$.
First-vertex evaluation gives a covariant functor
\[
 \rho_i:D_i\longrightarrow\Ctx(P_i),\qquad
 \rho_i(x)=P(\beta)\Gamma\quad\text{if }x(0)=(\beta,\Gamma).
\]
Indeed, transport sends $y(0)\to y(u(0))=x(0)$ to
$\rho_i(u):\rho_i(x)\to\rho_i(y)$. Since $h:i\to i'$ acts by
postcomposition on each $\beta$, the $\rho_i$ are strictly natural in $i$.
With $V_i=\rho_i^{-1}(H_{P_i})$ and $S_i=D_i[V_i^{-1}]$, they induce
a natural equivalence $\kappa:S\simeq LP$ by \code{Subdivision.equivalence}.

We first work with the underlying $\infty$-categories. The evaluations
give a cylinder from the diagram $(ND_i)_i$ to $G$. On the sieve, this
cylinder is induced by the functors $\nu_i\rho_i$. Composing it with
the cylinder from $G$ to $E$ constructed in Section~\ref{sec:relative}.1
gives a comparison whose components invert the marked arrows.

Choose a composite $\theta$ of $L\nu$ and $e$ on the sieve, together
with its witnessing $2$-simplex. Relative descent (\code{Descent.lift})
gives a comparison $\bar\epsilon:S\to E$ with the chosen composite of
$\kappa|_{NI_r}$ and $\theta$ prescribed on the sieve. The vertexwise
identifications make $\bar\epsilon$ a natural equivalence
(\code{Assemble.invertible}). Cancelling $\kappa$ relative to the sieve
and lifting the resulting equivalence to $\T$ gives
\[
 \epsilon:LP\simeq E,\qquad \epsilon|_{NI_r}=\theta.
\]
The chosen $2$-simplex now supplies the required comparison triangle.
If $E(\alpha)$ is an equivalence, naturality of $\epsilon$
makes $LP(\alpha)$ an equivalence. Passing to homotopy categories
gives $P(\alpha)\in W$, as required in Theorem~\ref{thm:relative}.

\section{One reconstruction for all faces}\label{sec:proof}

We return to the boundary problem of Section~\ref{sec:test}. Fix $M,N$ and let
$p:X\to Y$ be the map in~\eqref{eq:p}. Given a boundary
$t:\partial\Delta^n\to X$, Lemma~\ref{lem:finite} supplies a full
subcategory $\C_0\subseteq\C$ on finitely many models, including $M,N$.
Write $\X_0$ for its localization at the induced marking and
$i:\X_0\to\X$ for the functor induced by inclusion. We have
\[
  t\simeq i_*t_0,\qquad
  \partial\Delta^n\xrightarrow{t_0}\Map_{\X_0}(M,N)
                   \xrightarrow{i_*}X .
\]
We will reconstruct models on the full subcategory of $\T$ spanned
by their localizations. Comparing the reconstruction with $i$
on all of $\X_0$ will give one homotopy on the whole boundary.

\subsection{Reconstruction on a full subcategory}

First let $D:K\to\T$ be any diagram indexed by a small quasicategory.
Its category of simplices $\Delta/K$ is ordinary, so we can apply
Theorem~\ref{thm:relative} after restriction along the last-vertex map
$\lambda_K:N(\Delta/K)\to K$. This map sends each simplex to its final
vertex. It sends a map of simplices given by $\theta:[m]\to[n]$ to the
edge from $\theta(m)$ to $n$ in the target simplex. In particular,
$\theta(m)=n$ gives an identity. The last-vertex localization
theorem~\cite{Stevenson}, formalized in \code{Realization.LastVertex},
presents $K$ by inverting these last-vertex-preserving arrows.

Realize $D\lambda_K$ with empty sieve. The resulting strict diagram
$S:\Delta/K\to\C$ sends the last-vertex-preserving arrows into $W$.
Its image $[S]$ in $\X$ therefore descends to a functor $R:K\to\X$
with an equivalence $\delta:R\lambda_K\simeq[S]$. The composite
\[
    LR\lambda_K\xrightarrow[\simeq]{L\delta} L[S]
                 \xrightarrow{\simeq}D\lambda_K
\]
descends to an equivalence $\epsilon:LR\simeq D$ by full faithfulness
of restriction along $\lambda_K$. The Lean structure
\code{ReconstructionData} retains $S,\delta$ together with $R,\epsilon$.
We will need the strict diagram $S$ again.

For a full inclusion $D:K\hookrightarrow\T$ on a small set of vertices,
the homs $\Fun_{\lcc}(\E,\E')\core$ of the simplicial category presenting
$\T$ admit small presentations. The coherent nerve on the selected
vertices therefore has a small presentation as well. Lean constructs
a simplicial isomorphism with the actual full subcomplex and transports
the reconstruction back along it. This proves part~3 of
Theorem~\ref{thm:main}. Taking $K=\Delta^0$ in the general construction
already gives essential surjectivity of $L$.

\subsection{Recovering the prescribed endpoints}

We compare a given diagram of models with the reconstruction of its
image. This step uses relative realization a second time, with the two
diagrams prescribed at the outer vertices of a cospan.

\begin{lemma}[Comparison on a small diagram]\label{lem:unit}
Fix a full inclusion $D:K\hookrightarrow\T$ on a small set of vertices
and let $R$ be the reconstruction above. Let $F:I\to\C$ be a diagram
indexed by a small ordinary category such that $LF$ takes
values in $K$. Put $I'=I[(F^{-1}W)^{-1}]$, let $i:I'\to\X$ be the
induced diagram and write $m:I'\to K$ for the corestriction of $Li$.
For any fixed equivalence $\epsilon:LR\simeq D$, there is a natural
equivalence $\eta:i\simeq Rm$ with $(\epsilon m)L\eta\simeq\id_{Li}$.
\end{lemma}
\begin{proof}
Let $f:NI\to K$ be the restriction of $m$ along the localization
$NI\to I'$. Using a small presentation of $K$, compare the two strict
diagrams
\[
 \Delta/NI\xrightarrow{\mathrm{last}} I\xrightarrow{F}\C,
 \qquad
 \Delta/NI\xrightarrow{\Delta/f}\Delta/K\xrightarrow{S}\C .
\]
Their images in $\X$ are equivalent to $[F]\lambda_{NI}$ and
$Rf\lambda_{NI}$, respectively, by naturality of the last-vertex
map and the equivalence $\delta$. After applying $L$, both are naturally
equivalent to $Df\lambda_{NI}$.

Apply~\eqref{eq:zig} with indexing category $\Delta/NI$ and with
$Df\lambda_{NI}$ at the middle vertex of the cospan. The resulting
zigzag consists of objectwise weak equivalences, so it identifies
the two diagrams in $\Fun(N(\Delta/NI),\X)$.
Full faithfulness of restriction first along $\lambda_{NI}$ and then
along $NI\to I'$ gives $\eta_0:i\simeq Rm$.

To obtain compatibility with the specified $\epsilon$, work in the
homotopy categories of diagrams. The composite $(\epsilon m)L\eta_0$
is an automorphism of $Li=Dm$. Since $D$ is a full inclusion, this
automorphism is $D\alpha$ for an automorphism $\alpha$ of $m$.
Put $\eta=R(\alpha^{-1})\eta_0$. Naturality of $\epsilon$ gives
\[
  (\epsilon m)L\eta
    =(\epsilon m)LR(\alpha^{-1})L\eta_0
    =D(\alpha^{-1})(\epsilon m)L\eta_0
    =\id_{Li}.
\]
Representing $\eta$ by an edge turns the equality of classes into a
path from the composite to the identity in the mapping space of
diagrams. This is the correction in \code{Reconstruction.Correction}.\qed
\end{proof}

\subsection{Constructing a homotopy section}

Apply Lemma~\ref{lem:unit} to $\C_0\hookrightarrow\C$ and the full
subcategory $K$ spanned by its localized objects. Thus $Li=Dm$ for
$m:\X_0\to K$. For $v:LM\to LN$ in $\T$, use fullness of $D$ to view
$v$ in $K$ and set
\begin{equation}\label{eq:section}
    s_0(v)=\eta_N^{-1}\circ R(v)\circ\eta_M .
\end{equation}
This defines a map $s_0:Y\to X$. In Lean, the passage to $K$ uses a
homotopy inverse of the map on mapping spaces induced by $D$.
Precomposition with $\eta_M$ and postcomposition with $\eta_N^{-1}$
likewise define a map of mapping spaces. Thus naturality of $\eta$ gives $s_0p i_*\simeq i_*$.
Naturality of $\epsilon$ identifies $ps_0$ up to homotopy with
\[
 v\longmapsto (\epsilon_N L\eta_N)^{-1}\,v\,(\epsilon_M L\eta_M),
\]
where $\epsilon_M,\epsilon_N$ are the components at $LM,LN$.
Both changes of endpoints are invertible, so $ps_0$ is an equivalence.

The correction in Lemma~\ref{lem:unit} makes the comparison compatible
with a prescribed counit on the entire diagram. For the boundary
criterion, the two naturality arguments apply to any natural equivalence
$i\simeq Rm$, so we can use $\eta_0$ directly in~\eqref{eq:section}.
Lean's \code{normalize} obtains a homotopy section from these two
properties of $s_0$. Choose a homotopy inverse $g$ of $ps_0$ and put
$s=s_0g$. Then $ps\simeq\id_Y$ and
\[
 s p i_*=s_0g p i_*
 \simeq s_0g p(s_0p i_*)\simeq s_0p i_*\simeq i_* .
\]
The middle homotopy uses $g(ps_0)\simeq\id_Y$. For our boundary,
\[
 spt\simeq sp i_*t_0\simeq i_*t_0\simeq t .
\]
In \code{section_on_tests}, Lean obtains a single $s$ for an entire
finite family by factoring all its tests through the same stage.

Lemma~\ref{lem:boundary} now shows that $p$ is an equivalence.
Every vertex of $\X$ comes from a model, so $L$ is fully faithful.
Together with essential surjectivity, this proves part~1 of
Theorem~\ref{thm:main}. For part~2, the coherent nerve comparison gives
\[
 X\xrightarrow[\simeq]{p}Y
   \xleftarrow[\simeq]{c}\Fun_{\lcc}(LM,LN)\core .
\]
Lean defines $q$ in~\eqref{eq:main} as \code{contextLocalization_map}
by composing $p$ with a homotopy inverse of $c$. The lemma
\code{map_comparison} gives $cq\simeq p$, and \code{map_on_strict}
identifies the image of a strict homomorphism with its induced
functor up to a path.

\subsection{The space of compatible comparisons}

Since $L$ is now known to be an equivalence, we can treat \emph{any} fixed
$D,R,\epsilon$ as in part~4, even when the set of vertices of $K$
is large. Let $j:J\to\X$ and $m:J\to K$ satisfy $Lj=Dm$.
Postcomposition by $L$ induces an equivalence of functor categories.
Composition with $\epsilon m$ then gives an equivalence of spaces
\begin{equation}\label{eq:unitmap}
 \Map_{\Fun(J,\X)}(j,Rm)\longrightarrow\Map_{\Fun(J,\T)}(Lj,Lj),
       \qquad \eta\longmapsto(\epsilon m)L\eta .
\end{equation}
Its homotopy fiber over $\id_{Lj}$ is contractible. Every $\eta$
in the fiber is invertible since $\epsilon m$ is invertible and
postcomposition by $L$ reflects equivalences.

Lean constructs composition in~\eqref{eq:unitmap} by a simplicial
family of triangles. For a simplicial set $A$ at level $u+1$, a map
from $A$ to the fiber \code{compatibleUnitSpace} specifies a family
of transformations $\eta$ over $A$ together with a homotopy on
$A\times\Delta^1$ from the family of composites $(\epsilon m)L\eta$
to the constant map with value $\id_{Lj}$.
The declaration \code{compatiblePairs} establishes a bijection between
maps into this fiber and the specified data, and
\code{compatiblePairs_restrict} proves that this bijection is natural in $A$.
For $A=\Delta^1$, a path between two pairs thus records a path of
transformations and a square with the two compatibility paths as
opposite sides. This identifies the fiber with the space
in~\eqref{eq:unit}, proving part~4 and completing the proof of
Theorem~\ref{thm:main}.

\section{The Lean formalization}\label{sec:lean}

Related formalizations include the internal languages of univalent
categories in UniMath~\cite{Weide} and the groupoid model of
Martin-L\"of type theory in HoTTLean~\cite{HoTTLean}.
The $\infty$-Cosmos project~\cite{InfinityCosmos} formalizes higher
category theory in Lean using the axioms of an $\infty$-cosmos.
Using Lean
and Mathlib~\cite{Lean,Mathlib}, we represent models of homotopy type
theory as Lean structures and show how localization interprets their
identity types, eliminators and univalence witnesses.

\subsection{Locating and checking the main theorem}

The archive~\cite{Artifact} contains 2,120 Lean modules. Starting from
\code{theorem_2_4}, we recursively trace references in the types and
bodies of declarations. This yields 25,507 project declarations,
including the theorem itself. Table~\ref{tab:lean} gives a route through the proof,
with module names relative to \code{HoTTTopos}. To follow the proof of
full faithfulness, start with \code{section_on_tests} in
\code{InternalLanguage.Faithful}. The call to \code{factor_small}
selects a single diagram for the tests. The call to \code{section_named}
constructs a homotopy section of the comparison map compatible with
this diagram. Specializing the family
to a single boundary gives \code{comparison_boundary}, the input to
the criterion of Lemma~\ref{lem:boundary}.

\begin{table}[ht]
\caption{Selected modules in the proof of the internal language theorem.}
\label{tab:lean}
\centering\small
\renewcommand{\arraystretch}{1.06}
\begin{tabular}{@{}l@{\qquad}l@{}}
\toprule
Module & Mathematical role\\
\midrule
\code{Models.StrictModel} & Contextual structure and universe coverage\\
\code{Semantics.Proposition23} & The functor $L$ and its restriction to strict maps\\
\code{InternalLanguage.Boundary} & Equivalence criterion for Kan complexes\\
\code{FiniteSupport.SmallFactor} & One small stage for a family of finite tests\\
\code{Strictification.Lemma34} & Split operations and rank bounds\\
\code{Realization.CoverageLift} & Exact decoding by two lifts\\
\code{Realization.Theorem31} & Relative realization of strict diagrams\\
\code{Reconstruction.Theorem41} & Descent along the last-vertex map\\
\code{Reconstruction.FullComparison} & Unit for a prescribed small diagram\\
\code{InternalLanguage.Faithful} & Full faithfulness for the constructed $L$\\
\code{InternalLanguage.Theorem24} & All four conclusions of Theorem~\ref{thm:main}\\
\bottomrule
\end{tabular}
\end{table}

\paragraph{Reusable results.}
Several steps of the proof apply independently of homotopy type theory.
\begin{center}
\small
\renewcommand{\arraystretch}{1.06}
\begin{tabular}{@{}l@{\qquad}l@{}}
\toprule
Lean declaration & General mathematical content\\
\midrule
\code{boundaryTest_iff} & Equivalence criterion for arbitrary Kan complexes\\
\code{FiniteSupport.factor_stages} & Finite support for mapping spaces of locally small relative categories\\
\code{Approx.equivalence} & Equivalence of localizations by finite approximation under two-out-of-three\\
\code{Descent.lift} & Coherent descent with a prescribed restriction to a subdiagram\\
\bottomrule
\end{tabular}
\end{center}

\begin{corollary}[Equivalence by finite stages]
Let $(C,W)$ be a locally small relative category, $x,y\in C$, and
$X=\Map_{C[W^{-1}]}(x,y)$.
For every finite set of objects $S$ containing $x,y$, let
$i_S:\Map_{C_S[W_S^{-1}]}(x,y)\to X$
be induced by inclusion of the full subcategory $C_S$ on $S$ with the
induced marking $W_S$. Let $p:X\to Y$ be a map of Kan complexes.
Suppose that for every such $S$ there exists $s_S:Y\to X$ such that
$ps_S$ is an equivalence and $s_Spi_S\simeq i_S$.
Then $p$ is an equivalence.
\end{corollary}
\begin{proof}
Every boundary $t:\partial\Delta^n\to X$ factors up to homotopy as
$i_St_S$ by \code{FiniteSupport.factor_stages}. Consequently,
\[
 s_Spt\simeq s_Spi_St_S\simeq i_St_S\simeq t.
\]
The boundary criterion (Lemma~\ref{lem:boundary}) gives the conclusion.\qed
\end{proof}

The Lean archive~\cite{Artifact} specifies the exact versions of Lean and
Mathlib required to reproduce the verification.
From the directory containing \code{lakefile.toml}, run \code{lake build}.
Save these lines as \code{Check.lean} and run \mbox{\code{lake env lean Check.lean}}.
\begin{lean}
import HoTTTopos.InternalLanguage.Theorem24\\
open HoTTTopos.InternalLanguage\\
\#check theorem\_2\_4\\
\#print axioms theorem\_2\_4
\end{lean}
The statement takes \code{h : UnboundedRanks} as an explicit argument.
The axiom query reports \code{propext}, \code{Classical.choice} and
\code{Quot.sound}. Each strict universe carries its own univalence
witness. For the universes built in Section~\ref{sec:graph}, the proof
constructs these witnesses inside the reconstructed model.

\subsection{Lifting a prescribed natural equivalence}\label{sec:lifting}

We now answer the lifting question from the introduction. For models
$M,N$, Lean writes the map $q$ of~\eqref{eq:main} as
\mbox{\code{contextLocalization_map M N}}. Fix translations $f,g:M\to N$
and a natural equivalence $a:q(f)\simeq q(g)$. The space of lifts is
the homotopy fiber over $a$ of the induced map on path spaces
\[
   \operatorname{Path}_{X}(f,g)\longrightarrow
   \operatorname{Path}_{\Fun_{\lcc}(LM,LN)\core}(q(f),q(g)).
\]
Here $X=\Map_{\X}(M,N)$ as in~\eqref{eq:p}. A point in the fiber
is a path $h:f\simeq g$ together with a homotopy from $q(h)$ to $a$.
Append the following lines to \code{Check.lean} and run
\mbox{\code{lake env lean Check.lean}} again.
\begin{lean}
open CategoryTheory.Limits HoTTTopos.Foundations\\
open HoTTTopos.Models HoTTTopos.Strictification.Tower\\
universe u\\[3pt]
theorem liftComparison (h : UnboundedRanks.\{u\}) (M N : StrictModel.\{u,u,u\}) :\\
\ind\ind $\forall$ f g a, IsSpaceEquivalence (terminal.from\\
\ind\ind\ind (Unit.fiber (mappingSpaceMap (contextLocalization\_map M N) f g) a)) :=\\
\ind fun f g a => Unit.fiber\_contractible \_ a\\
\ind\ind (((theorem\_2\_4 h).2.1 M N).onPaths f g)\\[3pt]
\#print axioms liftComparison
\end{lean}
Lean infers the type of $a$ from the endpoints $f,g$ and the comparison
map. The four conclusions form a conjunction, so the projection
\code{.2.1} selects part~2. Applying \code{onPaths}
gives the equivalence of path spaces, and \code{Unit.fiber_contractible}
shows that the map from its homotopy fiber to a point is an equivalence.
In particular, any two lifts $(h_0,H_0)$ and $(h_1,H_1)$ of $a$ are
connected by a homotopy between $h_0$ and $h_1$ compatible with
$H_0$ and $H_1$. The final query reports the same three axioms.

\section{Conclusion}

The proof of the internal language conjecture rests on two finiteness
arguments. To reconstruct strict
models, we start from a common univalent classifier for a finite list
of families and construct one decoder that recovers each prescribed
type exactly. To recover higher homotopies between translations, we
represent each simplex boundary up to homotopy using only finitely
many models. Just as one universe serves the whole list of types, one
reconstruction serves all faces of the boundary. The boundary criterion
allows us to prove full faithfulness one boundary at a time. The relative
realization theorem connects these two arguments. The first ensures
that each reconstructed model has enough univalent universes. The second
uses the theorem twice. We first reconstruct models on the full
subcategory spanned by the localizations of the finitely many models
involved in the boundary. We then apply the theorem again
with the original and reconstructed diagrams prescribed at the outer
vertices of a cospan. The resulting comparison is natural and thus
applies to all faces of the boundary at once.

As a concrete consequence of the lifting result in
Section~\ref{sec:lifting}, take $M=N$ and $f=g=\id_M$. The comparison \code{map_on_strict} for the identity
gives a path from $\id_{LM}$ to $q(\id_M)$. Changing the basepoint
along this path gives an equivalence of spaces
\[
 \Omega_{\id_M}\Map_{\X}(M,M)\simeq
 \operatorname{Aut}_{\Fun_{\lcc}(LM,LM)}(\id_{LM}).
\]
Thus a natural automorphism of the identity functor on localized
contexts determines a self-homotopy of the identity translation, with
a contractible space of ways to realize the given automorphism.

\end{document}